\documentclass[a4paper,11pt]{article}

\usepackage[T1]{fontenc}
\usepackage[utf8]{inputenc}
\usepackage{lmodern}
\usepackage{microtype}

\usepackage{amsmath,amssymb,amsfonts,mathtools, amsthm, euscript, comment}
\usepackage{dsfont}

\usepackage{graphicx}
\usepackage{tikz, pgfplots}
\usetikzlibrary{positioning}
\usetikzlibrary{3d}
\pgfplotsset{compat=1.18}
\usepackage{xcolor}

\usepackage{blindtext}
\usepackage{authblk} 

\usepackage[hidelinks]{hyperref}
\usepackage{orcidlink} 

\usepackage[
    backend=biber,
    style=numeric,
    giveninits=true,
    maxbibnames=99,
    url=false,
    doi=false
]{biblatex}
\newtheorem{prop}{Proposition}[section]
\newtheorem{theorem}[prop]{Theorem}
\newtheorem{lemma}[prop]{Lemma}
\newtheorem{corollary}[prop]{Corollary}

\theoremstyle{definition}
\newtheorem{definition}[prop]{Definition}

\theoremstyle{remark}
\newtheorem{remark}[prop]{Remark}

\numberwithin{equation}{section}

\def\P{\mathbf{P}}

\def\R{\mathbb{R}}
\def\N{\mathbb{N}}

\def\1{\textbf{1}}

\newcommand{\indic}[1]{\ensuremath{\mathbf{1}_{#1}}}

\def\F{\mathcal{F}}

\newcommand{\tronc}[3]{\left.#1\right|_{#2}^{#3}}

\def\dif{\operatorname{ d}\!}

\def\R{{\mathbb R}}

\def\N{{\mathbb N}}

\def\P{\mathbb P} 

\def\X{\mathbb X}
\def\M{\mathbb M}

\def\car#1{{\mathbf 1}}

\newcommand{\esp}[1]{{\mathbb E}\left[#1\right]}      

\def\PP{\mathcal P} 
\def\LG{\mathcal L}

\def\WW{{\mathcal{W}}}
\def\F{{\mathcal F}} 
\def\B{{\mathcal B}} 

\def\d{\operatorname{d}\!}  
\def\/{\,|\,}   
\newcommand{\var}{\operatorname{Var}} 
\newcommand{\Dom}{\operatorname{Dom}}

\def\Leb{\ell} 

\def\NC{{\mathfrak N}} 
\def\FNC{{\mathfrak N \textsuperscript{f}}} 

\def\supp{\operatorname{supp}}

\def\eqdist{\overset{\mathcal{D}}{=}} 
\def\cvdist{\overset{\mathcal{D}}{\longrightarrow}} 

\title{Additive LePage representation and consequences}
\author{H. Adrat, L. Coutin, L. Decreusefond, L. Huang}
\date{2026}

\begin{document}
\maketitle{}
\begin{abstract}
  This paper uses the LePage representation to transfer tools from Poisson space
  to stable laws. We derive Poincaré, logarithmic Sobolev and concentration
  inequalities for $\alpha$-stable distributions by transferring their Poisson-space counterparts. The
Poincaré inequality is obtained in a nonlocal form, sharp in the symmetric
Cauchy case, and the concentration inequality gives exponential bounds for
bounded functionals despite the heavy tails. We also quantify the stable central limit theorem for triangular arrays with non-integrable increments. The convergence rates are determined by the tail behavior of the underlying distribution. This approach unifies functional inequalities and limit theorems for heavy-tailed distributions. It provides a new framework for studying stable laws through their Poisson space representations.
\end{abstract}


\section{Introduction}
\label{sec:intro}

Stable distributions occupy a distinguished place among probability laws: they are the only possible non-degenerate limits of properly normalized 
sums of independent, identically distributed random variables, and they are entirely characterized through the Lévy--Khintchine formula by a scale, 
a skewness and a stability parameter. This characterization, however, is analytic rather than constructive: 
except for a few special cases, including the Gaussian, Cauchy and Lévy distributions, 
an $\alpha$-stable random variable has no closed-form density, and the classical proofs of its properties rely almost exclusively on Fourier analysis. 
In~\cite{Davydov2008}, it is shown that stability can be recast in a purely algebraic and probabilistic language: 
given a semi-group $\X$ with internal law $+$ and a family of automorphisms $(D_a,\, a\in(0,1])$ of $\X$, a law $\mu$ on $\X$ is $(+,D,\alpha)$-stable whenever, 
for $X, X',X''$ independent with law $\mu$,
\begin{equation*}
    D_a X' + D_b X'' \overset{D}{=} X, \text{ for all } a,b\in(0,1] \text{ such that } a^\alpha + b^\alpha=1.
\end{equation*}
Specializing to $\X=\R$ and $D_ax=ax$ recovers the usual sum-stable laws, while other choices yield max-stable laws and $\alpha$-stable random sets.
Within this unified framework, Davydov, Molchanov and Zuyev~\cite{Davydov2008} established a constructive counterpart to the Lévy--Khintchine formula:
under the assumptions of their framework, every $(+,D,\alpha)$-stable random element $X$ admits the LePage representation
\begin{equation}
    \label{eq:lepage-intro}
    X\overset{D}{=}\sum_{n\geq1}D_{\Gamma_n^{-1/\alpha}}W_n,
\end{equation}
where $(\Gamma_n,\,n\geq1)$ are the arrival times of a rate-one Poisson process on the half-line and $(W_n,\,n\geq1)$ are i.i.d.\ copies of a fixed random element, 
independent of $(\Gamma_n, \, n \geq1)$; in the classical real-valued setting, see also~\cite[Proposition~1.4.1]{samorodnitsky_stable_1994}.
Equivalently, $X$ is the image, under an explicit map built from $D$ and $+$, of a marked Poisson point process.
Although truncations of the LePage series may converge slowly and is not necessarily the most efficient simulation method, 
the representation is especially valuable as a structural tool and it raises a natural question, 
which is the starting point of the present paper: rather than simulating $X$, 
can the representation~\eqref{eq:lepage-intro} be used to {transfer} to $X$ the rich analytic and probabilistic machinery that is available on Poisson space?

Two families of such results are of particular interest to us. The first consists of the functional inequalities 
(Poincaré, logarithmic Sobolev, and the associated concentration of measure phenomenon) that hold for functionals of a Poisson point process and mirror, 
in that setting, the classical Gaussian inequalities. The second is Stein's method on the Poisson space, together with the Stein--Dirichlet representation formula, 
which turns qualitative limit theorems into quantitative rates of convergence. 
Both classes of results are by now completely standard when the underlying object is a Poisson functional; our contribution is to observe that, 
because an $\alpha$-stable random variable is itself the image of a marked Poisson point process through the LePage map, both classes of results transfer,
after a suitable change of variables, to functionals of $X$ itself. This is the single unifying idea behind the two a priori unrelated questions treated below: 
bounding $\operatorname{Var}(F(X))$ or the entropy of $F(X)$ on the one hand, 
and quantifying the speed of convergence in the stable central limit theorem on the other, are both instances of pushing forward, 
along the same explicit transformation, an inequality or an identity that is native to the Poisson space.

More precisely, in Section~\ref{sec:functional_inequalities} we write $X$ as $T(\Phi)$, where $\Phi$ is a Poisson point process on $\mathbb R_+\times\mathbb R$ 
with intensity $\Leb^+\otimes\mu$, $\mu$ being the law of $W_1$, and $T$ is the semi-group morphism
\begin{equation*}
    T \left( \sum_i \delta_{(s_i,x_i)} \right) = \sum_i s_i^{-1/\alpha}x_i.
\end{equation*}
Lifting a functional $F$ of $X$ to a functional $\widetilde F = F\circ T$ of $\Phi$, applying the Poincaré, log-Sobolev and concentration inequalities 
available for Poisson functionals to $\widetilde F$, and undoing the lift through the morphism property of $T$ and a change of variables produces genuine Poincaré, 
log-Sobolev and concentration inequalities for the law of $X$. In the symmetric case, the resulting bound involves only the moment $\esp{|W_1|^\alpha}$, 
and specializing to $\alpha=1$ yields explicit Poincaré
and log-Sobolev inequalities for the Cauchy distribution, the former being provably sharp. An additional interest
of this LePage route to functional inequalities is that it uses only the Poisson-space
inequalities and the morphism property~\eqref{eq:morphism_T}, and hence applies verbatim in any convex cone where a
LePage representation holds (for instance to max-stable vectors, see~\cite{Costaceque24_mlti}).

In Section~\ref{sec:stable_CLT_non_integrable}, we use the same representation for a different purpose: 
to quantify the stable central limit theorem for triangular arrays with non-integrable increments. 
Writing the normalized partial sums $S_n = \sum_{j\le n}X_{n,j}$ as $\int x \, \d \Phi_n(x)$ for a binomial point process $\Phi_n$ with the appropriate control
measure, and the limiting stable law $S_\alpha$ as $\int x \, \d \Phi(x)$ for the corresponding Poisson process, 
the problem of bounding the distance between $S_n$ and $S_\alpha$ becomes a problem of comparing two point processes with close but distinct intensities. 
This is precisely the situation addressed by the Malliavin--Stein method on the Poisson space: the Stein--Dirichlet formula expresses the discrepancy between
$\esp{F(\Phi_n)}$ and $\esp{F(\Phi)}$ as an integral involving the difference of the two control measures, 
which can then be estimated by a truncation argument together with a (fractional) integration by parts. 
Because the test functions $\psi \in \F_\varepsilon$ that we consider are only Hölder continuous, the usual Wasserstein-1 distance is unavailable, 
and we work instead with the distance induced by $\F_\varepsilon$, in the spirit of~\cite{Chen2022}. We obtain an explicit rate of convergence, whose order is
governed by the rate at which the slowly varying function associated with the tail of $X$ stabilizes.

\paragraph{Related work.}
Transporting a functional inequality from a reference measure to a target measure via an explicit transformation is a recurrent theme in the analysis of non-Gaussian, 
and in particular heavy-tailed, measures, and our use of the LePage map belongs to this tradition. The prototypical example is the family of weighted Poincaré, 
Brascamp--Lieb and Cheeger inequalities obtained in~\cite{Bobkov2009} for the multivariate Cauchy distribution and, more generally, for $\kappa$-concave measures, 
by realizing these laws as images of the uniform measure on a sphere, itself a limit of Gaussian-type constructions; 
sharp Sobolev-type refinements for Cauchy measures were subsequently obtained in~\cite{Bobkov2022}. 
A Lyapunov-function approach to weak and weighted Poincaré and Cheeger inequalities that covers a large class of heavy-tailed measures 
and recovers the Cauchy case by a change of variables is developed in~\cite{CGGR10}. 
A one-dimensional, Fokker--Planck-based treatment of Poincaré and log-Sobolev inequalities with polynomial tails, including the Cauchy and inverse-Gamma densities, 
appears in~\cite{BGT20}. More recently, this philosophy of transferring inequalities has continued to be developed: 
weighted and perturbed versions of the weak Poincaré inequalities of Bobkov--Ledoux type were revisited in~\cite{WFI26}, while a systematic derivation of Poincaré, 
log-Sobolev and Beckner inequalities for weighted Gaussian measures, together with stability estimates obtained by a duality (i.e., transformation) argument, 
was carried out in~\cite{LSB26}. Our contribution to this circle of ideas is to replace the ad hoc geometric transformations used in these works, 
such as spherical projections and changes of variables tailored to a specific density, by the LePage representation itself, 
which has the advantage of applying uniformly to the whole class of stable laws and of transporting, in addition to Poincaré and log-Sobolev inequalities, 
the full concentration of measure inequality for Poisson functionals.

The quantitative stable central limit theorem has likewise received sustained attention through Stein's method over the last decade. 
Stein's equation for the $\alpha$-stable law, solved via a fractional derivative in place of the usual second-order operator, 
was first exploited in~\cite{Xu2019,chen:nourdin:xu:2018} to obtain rates of convergence in the Wasserstein-1 distance for random walks in the normal domain of attraction. 
The integrability assumption on the increments was removed in~\cite{Chen2022}, introducing in the process the truncation and Hölder test-function techniques 
that we adapt here. The multivariate case was settled in~\cite{Chen24}, and the total variation distance (which requires yet another class of test functions) 
was obtained in~\cite{LXY23}. Closer to the present approach, a rate of convergence for the functional stable central limit theorem, 
i.e.\ at the level of stable Lévy processes rather than of a single stable random variable, was obtained in~\cite{Huang2024} using the same Poisson-space
representation of the limiting process.

\section{Preliminaries}
\label{sec:preliminaries}
The following notions concern point process theory and come essentially from \cite{Daley2003,Decreusefond2022}.
Let $E$ be a locally compact Polish space endowed with its Borel $\sigma$-algebra $\B(E)$. 
We denote by $\NC(E)$ the space of locally finite counting measures on $E$, and by $\FNC(E)$ the space of finite configurations.
We recall that a configuration (respectively, a finite configuration) on $E$ is a locally finite (respectively, finite) set of points in $E$.
Equivalently, a sequence $\omega = (x_n, \, n \geq 1)$ of distinct elements of $E$ is identified with the measure
\begin{equation*}
    \omega = \sum_{n \geq 1} \delta_{x_n} \in \NC(E).
\end{equation*}
For $\omega \in \NC(E)$ and $A \in \B(E)$, we write $\omega(A)$ for the number of points of $\omega$ in $A$, and we denote $|\omega| \coloneqq \omega(E)$.
For $x \in E$, we define the add and remove operators
\begin{equation*}
    \omega \oplus x =
    \left\{ \begin{array}{l}
        \omega, \text { if } x \in \omega, \\
        \omega \cup\{x\}, \text { if } x \notin \omega.
    \end{array} \right.
    \; ; \; \;
    \omega \ominus x=
    \left\{ \begin{array}{l}
        \omega \setminus \{x\}, \text { if } x \in \omega, \\
        \omega, \text { if } x \notin \omega.
    \end{array} \right.
\end{equation*}
More generally, for $\xi \in \NC(E)$, we write $\omega \oplus \xi$ and $\omega \ominus \xi$ to denote union and difference of configurations, respectively.
We recall basic properties of Poisson and Binomial point processes, their Campbell--Mecke formulas, and the functional inequalities satisfied by the Poisson processes.
Standard references include \cite{DaleyVereJones2008,LastPenrose2017,Decreusefond2022}.
\begin{definition}[Poisson point process]
    Let $\sigma$ be a Radon measure on $E$. A point process $\Phi$ on $E$ is a Poisson point process with intensity measure~$\sigma$
    if for every $A \in \B(E)$ with $\sigma(A) < \infty$, $\Phi(A)$ follows a Poisson distribution with parameter $\sigma(A)$,
    and counts on disjoint sets are independent.
\end{definition}
From a Poisson point process $\Phi$ with intensity $\sigma$, we can construct a marked Poisson point process $\widehat{\Phi}$ on $E \times \M$ 
with intensity $\sigma \otimes Q$ by sampling, independently for each point of $\Phi$, a mark in $\M$ according to $Q$.
\begin{definition}[Binomial point process]
    Let $\varrho$ be a probability measure on $E$ and $n \ge 1$. A Binomial point process with parameter $n$ and supported by $\varrho$
    is a configuration consisting of $n$ independent points sampled according to $\varrho$.
\end{definition}
The following integral identities play a central role in our proofs.
\begin{theorem}[Campbell--Mecke formula for Poisson point processes {\cite{LastPenrose2017}}]
    \label{th:campbell_PPP}
    Let $\Phi$ be a Poisson point process with intensity $\sigma$. For every measurable function $G \colon E \times \NC(E) \to \R_+$,
    \begin{equation*}
        \esp{\sum_{x \in \Phi} G(x, \Phi \ominus x)} = \int_E \esp{G(x, \Phi)} \, \sigma(\d x).
    \end{equation*}
\end{theorem}

\begin{theorem}[Campbell--Mecke formula for Binomial point processes {\cite{DecreusefondSchulteThale2016}}]
    \label{th:campbell_BPP}
    Let $\Phi_n$ be a Binomial point process with parameter $n$ supported by $\varrho$. For every measurable function $G \colon E \times \NC(E) \to \R_+$,
    \begin{equation*}
        \esp{\sum_{x \in \Phi_n} G(x,\Phi_n)} = n \int_E \esp{G(x,\Phi_{n-1} \oplus x)} \, \varrho(\d x),
    \end{equation*}
    where $\Phi_{n-1}$ is a Binomial point process with $n-1$ points. As a consequence, for every bounded measurable function $F \colon \NC(E) \to \R$, we have
    \begin{multline}
        \label{eq:campbell_mecke_binomial}
        \esp{\sum_{x\in \Phi_{n}} \left(F(\Phi_{n} \ominus x) - F(\Phi_{n})\right)} \\
        = -n \, \esp{\int_{E} \left(F(\Phi_{n-1} \oplus x) - F(\Phi_{n-1}) \right) \, \varrho(\d x)}.
    \end{multline}
\end{theorem}
From now on, we consider a Poisson point process $\Phi$ on $E$ with intensity~$\sigma$. 
We denote by $\pi^\sigma$ the Poisson measure of intensity $\sigma$, which is the law of $\Phi$.
We define the domain of the gradient by:
\begin{equation*}
    \Dom D \coloneq \left\{ F \colon \NC(E) \to \R, \; \esp{ \int_{E} \left| F(\Phi \oplus x) - F(\Phi) \right| \sigma(\d x)} < \infty \right\}.
\end{equation*}
For $p \ge 1$, we also consider the sets
\begin{equation*}
    \WW_D^{1,p} \coloneq
    \left\{
    F \colon \NC(E) \to \R, \;
    \left\{
    \begin{array}{l}
        \esp{\left| F(\Phi) \right|^p} < \infty, \\
        \esp{ \displaystyle \int_{E} \left| F(\Phi \oplus x) - F(\Phi) \right|^p \sigma(\d x)} < \infty.
    \end{array}
    \right.
    \right\}.
\end{equation*}
With this, we can define the discrete gradient and recall the Poincaré, log-Sobolev and concentration inequalities for Poisson point processes.
For the Poincaré inequality on the Poisson space, see \cite{LastPenrose2017,Decreusefond2022};
the modified logarithmic Sobolev inequality is due to Wu~\cite{Wu2000}; the concentration inequality of
Theorem~\ref{th:concentration_PPP} can be found in~\cite{Decreusefond2022}, see also~\cite{HouPri02}.

\begin{definition}[Discrete gradient]
    \label{def:discrete_gradient_PPP}
    For $F \in \Dom D$, we define the discrete gradient of $F$ by:
    \begin{equation*}
        D_x F(\omega) = F(\omega \oplus x) - F(\omega).
    \end{equation*}
\end{definition}

\begin{theorem}[Poincaré inequality]
    \label{th:poincare_PPP}
    For every $F \in \WW_D^{1,2}$,
    \begin{equation*}
        \var(F) \le \esp{\int_{E} (D_x F)^2 \, \sigma(\d x)}.
    \end{equation*}
\end{theorem}

\begin{theorem}[Logarithmic Sobolev inequality]
    \label{th:log_sobolev_PPP}
    For $F \in \WW_D^{1,2}$ such that $F > 0$ a.e., it holds that:
    \begin{equation*}
        \mathrm{Ent}(F(\Phi)) \le \esp{ \int_{E} \Psi \left( F(\Phi), D_x F(\Phi) \right) \sigma(\d x)},
    \end{equation*}
    where:
    \begin{itemize}
        \item $\mathrm{Ent}(F(\Phi)) = \esp{F(\Phi) \log(F(\Phi))} - \esp{F(\Phi)} \log \esp{F(\Phi)}$;
        \item $\forall \, u>0, \; u+v >0, \; \Psi(u,v) \coloneq (u+v) \log(u+v) - u \log(u) - \left( \log(u) + 1 \right)v$.
    \end{itemize}
\end{theorem}
Expanding $\Psi$ in the previous inequality, we deduce
\begin{equation*}
    \esp{\psi F(\Phi)} - \psi \left( \esp{F(\Phi)} \right) \le \esp{ \int_{E} \left[ D_x \psi F(\Phi) - \psi' F(\Phi) D_x F(\Phi) \right] \sigma(\d x)},
\end{equation*}
where $\psi(x) = x \log(x)$; in other words,
\begin{multline*}
    \esp{\psi F(\Phi)} - \psi \left( \esp{F(\Phi)} \right) \\
    \le \esp{ \int_{E} \big( F(\Phi \oplus x) \left(\log F(\Phi \oplus x) - \log F(\Phi) - 1 \right) + F(\Phi) \big) \sigma(\d x)}.
\end{multline*}

\begin{theorem}[Concentration inequality]
    \label{th:concentration_PPP}
    Let $F \in \Dom D$. Assume that there exist positive constants $\lambda$ and $\kappa$ such that
    \begin{equation*}
        \left\{
        \begin{array}{l}
            \displaystyle \sup_{x \in E} \, D_x F(\phi) \le \lambda, \; \pi^{\sigma}(\d \phi)\text{-a.e.}, \\
            \displaystyle \sup_{\phi \in \NC(E)} \int_{E} |D_x F(\phi)|^2 \sigma(\d x) \le \kappa^2.
        \end{array}
        \right.
    \end{equation*}
    Then, for any $r > 0$, we have
    \begin{equation*}
        \pi^{\sigma} \left( F(\Phi) - \esp{F(\Phi)} > r \right) \le \exp \left( -\frac{r}{2 \lambda} \log \left(1 + \frac{r \lambda}{\kappa^2} \right) \right).
    \end{equation*}
\end{theorem}
We conclude this section by recalling the definition of stable distributions \cite{samorodnitsky_stable_1994}
and several fundamental results that will play a central role in Section~\ref{sec:stable_CLT_non_integrable}.
\begin{definition}[Stable distribution]
    A random variable $S$ is said to follow an $\alpha$-stable distribution, denoted by $S \sim S_\alpha(\gamma, \beta, \tau)$, 
    if its characteristic function $\varphi_S(t) = \esp{e^{it S}}$ can be expressed as:
    \begin{equation*}
        \varphi_S(t) =
        \begin{cases}
            \exp\left\{-\gamma^\alpha |t|^\alpha \left(1 - i\beta \operatorname{sgn}(t) \tan\left(\frac{\pi \alpha}{2}\right)\right) + i\tau t\right\} & \text{if } \alpha \neq 1, \\
            \exp\left\{-\gamma |t| \left(1 + i\beta \frac{2}{\pi} \operatorname{sgn}(t) \log |t|\right) + i\tau t\right\}                              & \text{if } \alpha = 1,
        \end{cases}
    \end{equation*}
    where $0 < \alpha \le 2$ is the stability parameter, which determines the thickness of the tails of the distribution,
    $\gamma > 0$ is the scale parameter, $\beta \in [-1, 1]$ is the skewness parameter, $\tau \in \R$ is the location parameter, 
    and $\operatorname{sgn}(t)$ is the sign function.
\end{definition}

\begin{definition}
    \label{def:domain}
    We say that a random variable $X$ is in the domain of attraction of a stable distribution $S_\alpha$ if there exist two sequences
    $(a_n)_{n \in \N}$ and $(b_n)_{n \in \N}$ such that
    \begin{equation*}
        \frac{X_1 + \dots + X_n - b_n }{a_n} \underset{ n \rightarrow +\infty}{\longrightarrow} S_\alpha,
    \end{equation*}
    where the $X_i$ are independent copies of $X$.
\end{definition}
The convergence appearing in Definition \ref{def:domain} is colloquially known as the stable central limit theorem,
and it is this convergence that we wish to quantify in Section~\ref{sec:stable_CLT_non_integrable}.
The main difference with the classical central limit theorem is the absence of a second moment for $X$.
Informally, the price to pay to get rid of a moment condition is a different normalization, and possibly a more complicated distribution than the Gaussian.
The main result that concerns us is the following characterization of the domain of attraction.
The next statement can be found as an exercise in \cite{samorodnitsky:taqqu:1996}, see also \cite{mijnheer1975sample}.

\begin{theorem}
    \label{thm:samo:taqqu:domain}
    Let $0<\alpha<2$. A random variable $X$ is in the domain of attraction of $S_\alpha$ if and only if its distribution function $F_X$ satisfies
    \begin{equation*}
        x^\alpha \Big(F_X(-x) + 1-F_X(x) \Big) = L(x), \quad x>0,
    \end{equation*}
    where $L$ is slowly varying, that is, for any $t>0$,
    \begin{equation*}
        \frac{L(tx)}{L(x)} \underset{ x \rightarrow +\infty}{\longrightarrow} 1,
    \end{equation*}
    and the tails are balanced: there exists $p\in[0,1]$ such that
    \begin{equation*}
        \frac{1-F_X(x)}{F_X(-x) + 1-F_X(x)} \underset{ x \rightarrow +\infty}{\longrightarrow} p.
    \end{equation*}
    In that case, the skewness parameter of the limit is $\beta = 2p-1$.
    In addition, the sequence $(a_n)_{n \in \N}$ has the limit
    \begin{equation*}
        \lim_{n \rightarrow + \infty} \frac{n L(a_n)}{a_n^\alpha} =
        \begin{cases}
            \Gamma(1- \alpha) \cos( \alpha \pi/2)                   & \mbox{ if } 0 < \alpha < 1 \\
            2/\pi                                                   & \mbox{ if } \alpha = 1     \\
            \frac{\Gamma(2-\alpha)}{\alpha -1} |\cos(\alpha \pi/2)| & \mbox{ if } 1 < \alpha < 2 \\
        \end{cases}
    \end{equation*}
    and the $(b_n)_{n \in \N}$ can be chosen as follows:
    \begin{equation*}
        b_n =
        \begin{cases}
            0                                                                    & \mbox{ if } 0 < \alpha < 1 \\
            n a_n \displaystyle\int_{-\infty}^{+\infty} \sin(x/a_n) \, \d F_X(x) & \mbox{ if } \alpha = 1     \\
            n \displaystyle\int_{-\infty}^{+\infty} x \, \d F_X(x)               & \mbox{ if } 1 < \alpha < 2 \\
        \end{cases}
    \end{equation*}
    In all cases, $a_n = n^{1/\alpha} L_0(n)$, where $L_0$ is slowly varying at infinity.
\end{theorem}
In particular, a random variable in the domain of attraction of a non-Gaussian stable distribution necessarily has regularly varying, hence heavy, tails.
A stereotypical example of a slowly varying function is the logarithm, but the class of such functions is richer.
The normal domain of attraction 
comprises distribution functions closely related to the Pareto distribution.
This class of distributions is easier to handle than the class of random variables that solely belong to the domain of attraction of a stable distribution 
and most quantitative results present in the literature are obtained in this setting, see, for instance, \cite{chen:nourdin:xu:2018,Chen24}.
In this series of papers, Stein's method is used in a rather classical way, first by solving Stein's equation 
(with a fractional derivative instead of the usual second derivative), then by quantifying the distance through a fine analysis of the semigroup.
Our method uses Stein's method on Poisson spaces and relies on the LePage representation formula for stable distributions given by~\eqref{eq:lepage-intro}.

\section{Functional inequalities}
\label{sec:functional_inequalities}

In this section, we establish the Poincaré, logarithmic Sobolev and concentration inequalities for the distribution of the random variable $X$
defined by the LePage representation formula~\eqref{eq:lepage-intro}.
Then, we present an application of these inequalities to the symmetric Cauchy distribution. 

\subsection{Functional inequalities on \texorpdfstring{$\alpha$}{alpha}-stable distributions}
We consider the random variable $X$ defined by~\eqref{eq:lepage-intro}.
Such a variable can be described using the Poisson representation of the $\alpha$-stable distribution (see~\cite{Davydov2008}),
that is, $X$ can be seen as the image of a marked Poisson point process on $\R_+ \times \R$ using the transformation~$T$ given by:
\begin{align}
    \label{eq:definition_T}
    T \colon \NC_{\R_+ \times \R}                           & \longrightarrow \R \notag                                                 \\
    \Phi = \displaystyle \sum_{i \ge 1} \delta_{(s_i, x_i)} & \longmapsto X = \displaystyle \sum_{i \ge 1} s_i^{-\frac{1}{\alpha}} x_i.
\end{align}
In this case, the intensity $\sigma$ of the marked Poisson point process is equal to $\Leb^{+} \otimes \mu$,
where $\mu$ is a probability measure on $\R$ corresponding to the distribution of $W_1$ in the LePage representation,
and the internal law of~$\R$ is simply the addition of real numbers.
Moreover, the transformation $T$ given by~\eqref{eq:definition_T} is a semi-group morphism,
in the sense that, since $\sigma$ is diffuse, $(s,x) \notin \Phi$ for $\sigma$-a.e.\ $(s,x) \in \R_+ \times \R$, and therefore

\begin{equation}
    \label{eq:morphism_T}
    T \left(\Phi \oplus \delta_{(s,x)} \right) = X + s^{-\frac{1}{\alpha}} x, \; \d s \otimes \mu(\d x)\text{-a.e.}
\end{equation}    

Our goal is to derive functional inequalities for the distribution of $X$ using the transformation $T$ 
and the functional inequalities satisfied by the Poisson point process $\Phi$.
We consider a measurable functional $F \colon \R \to \R$, and we define the functional $\widetilde{F} \colon \NC_{\R_+ \times \R} \to \R$ by
\begin{equation*}
    \widetilde{F} = F \circ T.
\end{equation*}
The main idea is to apply the functional inequalities of Section~\ref{sec:preliminaries} to $\widetilde{F}$ and then, using
\begin{equation*}
    F(X) = F(T(\Phi)) = \widetilde{F}(\Phi),
\end{equation*}
to derive their counterparts for $X$.
\begin{lemma}[Transfer of functional inequalities]
    \label{th:transfer_functional_inequalities}
    Let $I, J \subset \R$, and let $\varPsi_1 \colon I \to \R,\  \varPsi_2 \colon I \times J \to \R$ be measurable functions.
    Let $F \colon \R \to \R$ be measurable and define $\widetilde{F} = F \circ T$. 
    Assume that $F(X) \in I$, $\P$-a.e., and that $F \left( X + s^{-1/\alpha} x \right) \in J$  $\P\otimes\Leb^+ \otimes \mu$-a.e.
    Assume further that
    \begin{multline*}
        \esp{ \left| \varPsi_1 \left(F (X) \right) \right|} < \infty,  \text{ and } \\
        \esp{ \int_{\R} \, \int_{0}^{\infty} \left| \varPsi_2 \left( F(X), F(X + s^{-1/\alpha} x) \right) \right| \d s \, \mu(\d x)} < \infty.
    \end{multline*}
    If the functional inequality
    \begin{equation}
        \label{eq:general_inequality}
        \esp{\varPsi_1 \left(\widetilde{F} (\Phi)\right)}
        \le \esp{\int_{\R} \, \int_{0}^{\infty} \varPsi_2 \left(\widetilde{F}(\Phi), \widetilde{F}(\Phi \oplus \delta_{(s,x)}) \right) \d s \, \mu(\d x)}
    \end{equation}
    holds for the underlying Poisson point process $\Phi$, then the following counterpart for the law of $X$ holds:
    \begin{equation*}
        \esp{\varPsi_1 \left(F (X) \right)}
        \le \alpha \int_{\R} |x|^{\alpha} \left( \int_{A_x} \esp{\varPsi_2(F(X), F(X + z))} \, \frac{\d z}{|z|^{1 + \alpha}} \right) \mu(\d x),
    \end{equation*}
    where $A_x = \{ z \in \R : xz > 0 \}$.
\end{lemma}

\begin{proof}[Proof of Lemma~\protect\ref{th:transfer_functional_inequalities}]
    Since $\widetilde F = F\circ T$ and $X = T(\Phi)$, we have $\widetilde F(\Phi)=F(X)$.
    Therefore, by~\eqref{eq:general_inequality},
    \begin{align*}
        \esp{\varPsi_1 \left(F (X) \right)} 
                                            & = \esp{\varPsi_1 \left( \widetilde{F}(\Phi) \right)}                                                                           \\
                                            & \le \esp{\int_{\R_+ \times \R} \varPsi_2 \left(\widetilde{F}(\Phi), \widetilde{F}(\Phi \oplus \delta_{(s,x)}) \right) \d s \, \mu(\d x)}.
    \end{align*}
    Using the morphism property of $T$ given in Equation~\eqref{eq:morphism_T}, we deduce
    \begin{multline*}
        \int_{\R_+ \times \R} \esp{\varPsi_2 \left(\widetilde{F}(\Phi), \widetilde{F}(\Phi \oplus \delta_{(s,x)})\right)}  \d s \, \mu(\d x) \\
        = \int_{\R} \left( \int_{\R_+} \esp{\varPsi_2 \left( F(X), F(X + s^{-\frac{1}{\alpha}} x) \right)} \d s \right)\mu(\d x).
    \end{multline*}
    For fixed $x \neq 0$, consider the change of variables
    \begin{equation*}
        z = s^{-\frac{1}{\alpha}} x \; \Leftrightarrow \; s = |z|^{-\alpha} |x|^{\alpha}. 
    \end{equation*}
    It maps $\R_+$ onto $A_x = \{ z \in \R : xz > 0 \}$, so that
    \begin{multline*}
        \int_{\R_+} \esp{\varPsi_2 \left( F(X), F(X + s^{-\frac{1}{\alpha}} x) \right)} \d s \\
        = \alpha |x|^{\alpha} \int_{A_x} \esp{\varPsi_2(F(X), F(X + z))} \, \frac{\d z}{|z|^{1 + \alpha}} \cdot
    \end{multline*}
    Therefore,
    \begin{equation*}
        \esp{\varPsi_1 \left(F (X) \right)}
        \le \alpha \int_{\R} |x|^{\alpha} \left( \int_{A_x} \esp{\varPsi_2(F(X), F(X + z))} \, \frac{\d z}{|z|^{1 + \alpha}} \right) \mu(\d x).
    \end{equation*}
    Hence, we have established the analogous inequality for the law of~$X$.
\end{proof}

\begin{theorem}[Poincaré inequality for $\alpha$-stable distributions]
    \label{th:poincare_stable}
    Let $F \colon \R \to \R$ be measurable such that $F(X)\in L^2(\P)$. 
    Then,
    \begin{equation}
        \label{eq:poincare-stable}
        \var(F(X)) \le \alpha \int_{\R} |x|^{\alpha} \left( \int_{A_x} \esp{(F(X + z) - F(X))^2} \, \frac{\d z}{|z|^{1 + \alpha}} \right) \mu(\d x).
    \end{equation}
\end{theorem}

\begin{proof}[Proof of Theorem~\protect\ref{th:poincare_stable}]
    If the right-hand side of~\eqref{eq:poincare-stable} is infinite, there is nothing to prove. 
    We may therefore assume that it is finite. Define
    \begin{equation*}
        F_0(y) \coloneq F(y)-\esp{F(X)} 
    \end{equation*}
    and let $\widetilde F_0 \coloneq F_0\circ T$. Since $X=T(\Phi)$, we have 
    \begin{equation*}
        \esp{\widetilde F_0(\Phi)}=0, \text{ and } \var(F(X)) = \esp{\widetilde F_0(\Phi)^2}.
    \end{equation*}
    By the Poincaré inequality on the Poisson configuration space,
    \begin{equation*}
        \var(F(X)) = \var(\widetilde{F}(\Phi)) \le \esp{\int_{\R}\int_{\R_+} \left( \widetilde F_0\bigl(\Phi \oplus \delta_{(s,x)}\bigr) - \widetilde F_0(\Phi) \right)^2 \d s \, \mu(\d x)}.
    \end{equation*}
    Applying Lemma~\ref{th:transfer_functional_inequalities} with
    \begin{equation*}
        \varPsi_1(u)=u^2,
        \quad
        \varPsi_2(u,v)=(v-u)^2,
    \end{equation*}
    and observing that centering does not change the increments, 
    \begin{equation*}
        F_0(X+z)-F_0(X) = F(X+z)-F(X),    
    \end{equation*}
    gives
    \begin{equation*}
        \var(F(X)) \le \alpha\int_{\R}|x|^\alpha \left( \int_{A_x} \esp{\bigl(F(X+z)-F(X)\bigr)^2} \frac{\dif z}{|z|^{1+\alpha}} \right) \mu(\d x),
    \end{equation*}
    which is the desired inequality.
\end{proof}
In the case where the distribution of $X$ is symmetric, we can derive a more explicit form of the Poincaré inequality.
\begin{corollary}
    \label{cor:poincare_symmetric_stable}
    Assume that the distribution of $X$ is symmetric. Then, for every measurable function $F\colon\R\to\R$ such that $F(X)\in L^2(\P)$,
    \begin{equation}
        \label{eq:poincare-symmetric-stable}
        \var(F(X)) \le \frac{\alpha}{2} \, \esp{|W_1|^\alpha} \int_{\R} \esp{\bigl(F(X+z)-F(X)\bigr)^2} \frac{\d z}{|z|^{1+\alpha}} \cdotp
    \end{equation}
\end{corollary}

\begin{proof}[Proof of Corollary~\protect\ref{cor:poincare_symmetric_stable}]
    In the symmetric case, the positive and negative $\alpha$-moments of $\mu$ coincide. Hence,
    \begin{equation*}
        \int_{(0,+\infty)} x^\alpha \, \mu(\d x) = \int_{(-\infty,0)} |x|^\alpha \, \mu(\d x)
        = \frac12\int_{\R}|x|^\alpha \, \mu(\d x) = \frac12 \esp{|W_1|^\alpha}.
    \end{equation*}
    Since $A_x=(0,+\infty)$ for $x>0$ and $A_x=(-\infty,0)$ for $x<0$, Theorem~\ref{th:poincare_stable} gives
    \begin{multline*}
        \var(F(X)) \le \frac{\alpha}{2} \, \esp{|W_1|^\alpha} \left( \int_0^{+\infty} \esp{\bigl(F(X+z)-F(X)\bigr)^2} \frac{\d z}{z^{1+\alpha}} \right. \\
        \left. + \int_{-\infty}^0 \esp{\bigl(F(X+z)-F(X)\bigr)^2}\frac{\d z}{|z|^{1+\alpha}} \right).
    \end{multline*}
    Grouping the two integrals gives the result.
\end{proof}
Since the right-hand side of~\eqref{eq:poincare-stable} equals
    \begin{equation*}
\int_{\R}\esp{(F(X+z)-F(X))^2}\,\nu_X(\d z),
\end{equation*} where $\nu_X$ is the Lévy measure of $X$,
    inequality~\eqref{eq:poincare-stable} is a nonlocal Poincaré inequality for $\alpha$-stable laws. It is
closely related to the local Poincaré inequality for infinitely divisible
distributions of~\cite{Chen85} and to 
the weighted Poincaré inequality of~\cite[Theorem 3.1]{Bobkov2009}. More precisely, when $\alpha>1/2$, the latter
inequality can be recovered from Corollary~\ref{cor:poincare_symmetric_stable} by means of the weighted Hardy inequality
\begin{equation}
    \label{eq:Hardy_inequality}
    \int_{\R} \frac{g(z)^2}{|z|^{1+\alpha}} \, \d z \le \frac{4}{\alpha^2} \int_{\R} g'(z)^2 |z|^{1-\alpha} \, \d z,
\end{equation}
which is valid for every locally absolutely continuous function $g$ on $\R$
satisfying~$g(0)=0$ and for which the right-hand side is finite; 
see~\cite{hardy1952inequalities}.
Indeed, applying \eqref{eq:Hardy_inequality}, for fixed $x \in \R$, to
\begin{equation*}
    g_x(z) = F(x+z) - F(x),
\end{equation*}
and then integrating with respect to the law of $X$, we deduce from Corollary~\ref{cor:poincare_symmetric_stable} that
\begin{align}
    \label{eq:LePage_to_weighted_Poincare}
    \var(F(X)) &\le \frac{4C_\alpha}{\alpha^2} \int_{\R} \int_{\R} F'(x+z)^2 |z|^{1-\alpha} \, \d z \, \P_X(\d x) \notag \\
    &= \frac{4C_\alpha}{\alpha^2} \int_{\R} F'(y)^2 \left( \int_{\R} |z|^{1-\alpha} p_\alpha(y-z) \, \d z \right) \d y,
\end{align}
where $p_\alpha$ denotes the density of $X$ 
and, in the notation of Corollary~\ref{cor:poincare_symmetric_stable},
\begin{equation*}
    C_\alpha= \frac{\alpha}{2} \, \esp{|W_1|^\alpha}.
\end{equation*}
Recall the standard two-sided estimate (see \cite{zolotarev}): there exist constants $0 < c_\alpha^{-} \le c_\alpha^{+}$ such that
\begin{equation*}
    c_\alpha^{-}(1+|y|)^{-1-\alpha} \le p_\alpha(y) \le c_\alpha^{+}(1+|y|)^{-1-\alpha}, \quad y\in\R.
\end{equation*}
It follows that, for $\alpha>1/2$,
\begin{equation}
    \label{eq:stable_Hardy_kernel_bound}
    \int_{\R} |z|^{1-\alpha}p_\alpha(y-z) \, \d z \le K_\alpha (1+y^2) p_\alpha(y), \quad y \in \R,
\end{equation}
for some constant $K_\alpha>0$. Consequently,
\begin{equation}
    \label{eq:weighted_Poincare_from_LePage}
    \var(F(X)) \le C'_\alpha \int_{\R} F'(x)^2 (1+x^2) \, \P_X(\d x), \quad C'_\alpha=\frac{4 K_\alpha C_\alpha}{\alpha^2},
\end{equation}
which is precisely the weighted Poincaré inequality of \cite{Bobkov2009}, up to the value of the constant.
This shows that our LePage inequality (Corollary~\ref{cor:poincare_symmetric_stable}) for $\alpha$-stable distributions 
implies~\eqref{eq:weighted_Poincare_from_LePage} for the whole range $\alpha\in(1/2,2)$, including the Cauchy case $\alpha=1$.

\begin{theorem}[Logarithmic Sobolev inequality for $\alpha$-stable distributions]
    \label{th:log_sobolev_stable}
    Let $F \colon \R \to (0,+\infty)$ be a measurable function such that $\esp{F(X)} < \infty$ and $\esp{F(X)|\log F(X)|}<+\infty$.
    Then,
    \begin{multline*}
        \esp{F(X) \log F(X)} - \esp{F(X)} \log \esp{F(X)} \le \alpha \int_{\R} |x|^{\alpha} \\
        \left( \int_{A_x} \esp{ \Big( F(X+z) \left( \log \left( \frac{F(X+z)}{F(X)}\right) - 1 \right) + F(X) \Big)} \frac{\d z}{|z|^{1 + \alpha}} \right) \mu(\d x).
    \end{multline*}
\end{theorem}

\begin{proof}[Proof of Theorem~\protect\ref{th:log_sobolev_stable}]
    Set $m \coloneqq \esp{F(X)} = \esp{\widetilde F(\Phi)}$. By the logarithmic Sobolev inequality for the Poisson point process $\Phi$, we have
    \begin{multline*}
        \esp{\widetilde F(\Phi)\log\widetilde F(\Phi)} - m \log m \\
        \le \int_{\R_+\times\R} \esp{\widetilde F(\Phi \oplus \delta_{(s,x)}) 
        \left( \log \left( \frac{\widetilde F(\Phi \oplus \delta_{(s,x)})}{\widetilde F(\Phi)} \right) -1 \right) + \widetilde F(\Phi)} \d s \, \mu(\d x).
    \end{multline*}
    We apply Lemma~\ref{th:transfer_functional_inequalities} with
    \begin{equation*}
        \varPsi_1(u)=u\log u - u \log m, \; \varPsi_2(u,v) = v\left(\log \left( \frac{v}{u} \right) - 1\right) + u.
    \end{equation*}
    Since
    \begin{equation*}
        \esp{\varPsi_1(F(X))} = \esp{F(X)\log F(X)} - \esp{F(X)}\log\esp{F(X)},
    \end{equation*}
    the transfer lemma yields the desired result.
\end{proof}


\begin{theorem}[Concentration inequality for $\alpha$-stable distributions]
    \label{th:concentration_stable}
    Let $F\colon\R\to\R$ be a measurable function such that $\esp{|F(X)|}<+\infty$. Assume that there exist constants $\lambda,\kappa > 0$ such that
    \begin{equation*}
        \left\{
        \begin{array}{l}
            \displaystyle \sup_{z \in \supp \nu_{X}} \, (F(y+z) - F(y)) \le \lambda, \; \P_X(\d y)\text{-a.e.}, \\
            \displaystyle \sup_{y \in \R} \int_{\R_+ \times \R} \left| F \left( y + s^{-\frac{1}{\alpha}} x \right) - F(y) \right|^2 \d s \, \mu(\d x) \le \kappa^2.
        \end{array}
        \right.
    \end{equation*}
    Then, for any $r > 0$, we have
    \begin{equation}
        \label{eq:concentration-stable-Bennett}
        \P \left(F(X)-\esp{F(X)}>r\right) \le \exp\left( -\frac{\kappa^2}{\lambda^2} h\left(\frac{r\lambda}{\kappa^2}\right) \right),
    \end{equation}
    where $h \colon u \mapsto (1+u)\log(1+u)-u$. In particular,
    \begin{equation}
        \label{eq:concentration-stable-simplified}
        \P \left( F(X) - \esp{F(X)} > r \right) \le \exp \left( -\frac{r}{2 \lambda} \log \left(1 + \frac{r \lambda}{\kappa^2} \right) \right).
    \end{equation}
\end{theorem}

\begin{proof}[Proof of Theorem~\protect\ref{th:concentration_stable}]
    Set $G=F-\esp{F(X)}$ and $\widetilde G=G\circ T$. Then
    \begin{equation*}
        \widetilde G(\Phi)=G(X) \quad \text{and} \quad \esp{\widetilde G(\Phi)}=0.
    \end{equation*}
    Moreover, adding a constant does not change the add-one difference, and therefore
    \begin{align*}
        D_{(s,x)}\widetilde G(\Phi) &= G\left(X+s^{-1/\alpha}x\right)-G(X)\\
        &= F\left(X+s^{-1/\alpha}x\right)-F(X).
    \end{align*}
    It follows from the first assumption that
    \begin{equation*}
        \sup_{(s,x) \in \R_+ \times \supp \mu} D_{(s,x)} \widetilde{G}(\phi) \le \lambda, \; \pi^{\sigma}(\d \phi)\text{-a.e.}
    \end{equation*}
    Similarly, the second assumption gives
    \begin{equation*}
        \sup_{\phi \in \NC_{\R_+ \times \R}} \int_{\R_+ \times \R} |D_{(s,x)} \widetilde{G}(\phi)|^2 \d s \, \mu(\d x) \le \kappa^2.
    \end{equation*}
    Under the latter bounds, the standard concentration estimate for Poisson functionals (see \cite{Decreusefond2022}) gives, for every $\theta>0$,
    \begin{equation*}
        \esp{e^{\theta\widetilde G(\Phi)}} \le \exp\left( \frac{\kappa^2}{\lambda^2} \left(e^{\theta\lambda}-\theta\lambda-1\right) \right).
    \end{equation*}
    Hence, by Markov's inequality,
    \begin{align*}
        \P\left(F(X)-\esp{F(X)}>r\right) &= \P\left(\widetilde G(\Phi)>r\right) \\
        &\le e^{-\theta r} \, \esp{e^{\theta \widetilde G(\Phi)}} \\
        &\le \exp \left(-\theta r + \frac{\kappa^2}{\lambda^2} \left(e^{\theta\lambda}-\theta\lambda-1\right) \right).
    \end{align*}
    The right-hand side is minimized for
    \begin{equation*}
        \theta = \frac1\lambda \log\left(1+\frac{r\lambda}{\kappa^2}\right).
    \end{equation*}
    Substituting this value gives
    \begin{equation*}
        \P\left(F(X)-\esp{F(X)}>r\right) \le \exp\left(-\frac{\kappa^2}{\lambda^2} h\left(\frac{r\lambda}{\kappa^2}\right) \right),
    \end{equation*}
    which proves~\eqref{eq:concentration-stable-Bennett}.
    Finally, for every $u\ge0$, we have
    \begin{equation*}
        h(u)\ge\frac{u}{2}\log(1+u).
    \end{equation*}
    Applying this inequality with $u=r\lambda/\kappa^2$ gives~\eqref{eq:concentration-stable-simplified}.
\end{proof}

\subsection{Application to the symmetric Cauchy distribution}
\label{sec:cauchy_application} 
As a concrete illustration of the general $\alpha$-stable framework discussed above, we consider the Cauchy distribution.
Recall that the (symmetric) Cauchy distribution corresponds to the special case $\alpha = 1$.
Its probability density function with scale parameter $\gamma > 0$ is:
\begin{equation}
    \label{eq:cauchy_distribution}
    f(x) = \frac{1}{\pi \gamma} \frac{1}{1 + \left(\frac{x}{\gamma}\right)^2} \, \cdotp
\end{equation}
The Cauchy distribution is notable among symmetric stable distributions for admitting an explicit elementary density function.
Other classical stable distributions admitting an elementary density include the Gaussian distribution $(\alpha=2)$ and the one-sided Lévy distribution $(\alpha=1/2)$.

We use the LePage representation in the Cauchy case to write:
\begin{equation*}
    X \eqdist \sum_{n=1}^{\infty} \Gamma_n^{-1} W_n,
\end{equation*}
where $\Gamma_n$ are the arrival times of a Poisson point process on $\R_+$ with intensity~$1$, and $W_n$ are i.i.d. symmetric random variables on $\R$, 
independent of the sequence $(\Gamma_n)_{n \ge 1}$. According to \cite{LePageWoodroofeZinn1981}, one convenient normalization is to choose $W_n$ such that
\begin{equation*}
    \esp{|W_1|} = \frac{2 \gamma}{\pi} \, ,
\end{equation*}
which yields precisely a $\mathrm{Cauchy}(0,\gamma)$ distribution.

With this normalization, we can apply the Poincaré inequality for $\alpha$-stable distributions to the Cauchy case and obtain the following result.
\begin{corollary}[Poincaré inequality for the symmetric Cauchy distribution]
    \label{cor:poincare_cauchy}
    Let $X \sim \mathrm{Cauchy}(0, \gamma)$. Then, for every measurable function $F \colon \R \to \R$ such that $F(X)\in L^2(\P)$, we have
    \begin{equation*}
        \var(F(X)) \le \frac{\gamma}{\pi} \int_{\R} \esp{(F(X + z) - F(X))^2} \, \frac{\d z}{z^2} \cdot
    \end{equation*}
\end{corollary}

\begin{remark}
    The constant in the Poincaré inequality of Corollary~\ref{cor:poincare_cauchy} is optimal. To see this, for $M>0$, consider the function
    \begin{equation*}
        F_M(x)=(-M)\vee x\wedge M.
    \end{equation*}
    Since $F_M$ is odd and $X$ is symmetric, we have $\esp{F_M(X)}=0$. Moreover,
    \begin{align*}
        \var(F_M(X)) &= \esp{X^2 \indic{\{|X|\leq M\}}} + M^2 \P(|X|>M) \\
        &= \frac{2\gamma}{\pi} \left(M-\gamma\arctan\left(\frac{M}{\gamma}\right) \right) + M^2\left(1-\frac{2}{\pi} \arctan\left(\frac{M}{\gamma}\right) \right).
    \end{align*}
    Since
    \begin{equation*}
        \arctan\left(\frac{M}{\gamma}\right) = \frac{\pi}{2}-\frac{\gamma}{M} + O \left(\frac1{M^3}\right),
    \end{equation*}
    it follows that
    \begin{equation}
        \label{eq:cauchy-truncation-variance}
        \var(F_M(X)) \underset{M\to+\infty}{\sim} \frac{4\gamma}{\pi} M.
    \end{equation}
    As for the right-hand side, for $|x|\leq M$ we have
    \begin{multline*}
        \int_0^{+\infty} \left(F_M(x+z)-F_M(x)\right)^2\frac{\d z}{z^2} = \int_0^{M-x}\d z \\
        + (M-x)^2\int_{M-x}^{+\infty}\frac{\d z}{z^2} = 2 (M-x).
    \end{multline*}
    Therefore, by symmetry,
    \begin{align*}
        \esp{\left[\int_0^{+\infty} \left(F_M(X+z)-F_M(X)\right)^2 \frac{\d z}{z^2} \right]\indic{\{|X|\leq M\}}} &= 2M\P(|X|\leq M) \\
        & \underset{M\to+\infty}{\sim}2M.
    \end{align*}
    On the other hand, the contribution of $\{X \ge M\}$ is zero. Moreover, since $F_M$ is $1$-Lipschitz and bounded by $M$, we also have
    \begin{equation*}
        |F_M(x+z)-F_M(x)| \le \min\{z, 2M\},
    \end{equation*}
    and consequently
    \begin{equation*}
        \int_0^{+\infty} \left(F_M(x+z)-F_M(x)\right)^2\frac{\d z}{z^2} \le \int_{0}^{2M} \d z + \int_{2M}^{+\infty} \frac{4M^2}{z^2} \d z = 4M.
    \end{equation*}
    Thus, the contribution of $\{X<-M\}$ is bounded by $4M \P(X<-M)=O(1)$.
    We conclude that
    \begin{equation}
        \label{eq:cauchy-positive-energy}
        \esp{\int_0^{+\infty} \left(F_M(X+z)-F_M(X)\right)^2 \frac{\d z}{z^2}} \underset{M\to+\infty}{\sim} 2M.
    \end{equation}
    Finally, since $F_M$ is odd and $X$ is symmetric,
    \begin{equation*}
        \esp{(F_M(X-z)-F_M(X))^2} = \esp{(F_M(X+z)-F_M(X))^2}.
    \end{equation*}
    Hence, by~\eqref{eq:cauchy-positive-energy},
    \begin{equation}
        \label{eq:cauchy-full-energy}
        \esp{\int_{\R} \left(F_M(X+z)-F_M(X)\right)^2 \frac{\d z}{z^2}} \underset{M\to+\infty}{\sim}4M.
    \end{equation}
    Combining~\eqref{eq:cauchy-truncation-variance} and~\eqref{eq:cauchy-full-energy}, we deduce that the constant $\gamma/\pi$ in
    Corollary~\ref{cor:poincare_cauchy} is indeed optimal.
\end{remark}

\begin{remark}
    Note that the right-hand side of the Poincaré inequality for the symmetric Cauchy distribution need not be finite for every function $F$ 
    such that $F(X)\in L^2(\P)$. We show, however, that it is finite whenever $F$ is also globally Lipschitz.

    Assume that $F$ is $k$-Lipschitz. On $[-1, 1]$, we have
    \begin{equation*}
        \esp{\int_{-1}^{1} \left(F(X+z)-F(X)\right)^2\frac{\d z}{z^2}} \le k^2\int_{-1}^{1} \d z = 2k^2.
    \end{equation*}
    We now consider the integral over $[1,+\infty)$. Using $(a-b)^2 \leq 2a^2+2b^2$, we obtain
    \begin{multline*}
        \esp{\int_1^{+\infty} \left(F(X+z)-F(X)\right)^2\frac{\d z}{z^2}} \\
        \le 2\esp{F(X)^2} + 2\int_{\R}F(y)^2 \left( \int_1^{+\infty}\frac{f(y-z)}{z^2}\,\d z \right)\d y.
    \end{multline*}
    Moreover, using the density of the Cauchy distribution, we have
    \begin{align*}
        \frac{1}{f(y)} \int_1^{+\infty}\frac{f(y-z)}{z^2}\,\d z &= \int_1^{+\infty} \frac{\gamma^2+y^2} {z^2\left(\gamma^2+(y-z)^2\right)} \,\d z \\
        &\lesssim \int_1^{+\infty}\frac{\d z}{z^2} + \int_1^{+\infty} \frac{\d z}{\gamma^2+(y-z)^2} \\
        &\le 1+\frac{\pi}{\gamma} \cdotp
    \end{align*}
    Thus,
    \begin{equation*}
        \esp{\int_1^{+\infty} \left(F(X+z)-F(X)\right)^2\frac{\d z}{z^2}} \lesssim \esp{F(X)^2}<+\infty.
    \end{equation*}
    The same argument, replacing $z$ by $-z$, gives
    \begin{equation*}
        \esp{\int_{-\infty}^{-1} \left(F(X+z)-F(X)\right)^2\frac{\d z}{z^2}} \lesssim \esp{F(X)^2}<+\infty.
    \end{equation*}
    Combining the three estimates, we conclude that
    \begin{equation*}
        \esp{\int_{\R} \left(F(X+z)-F(X)\right)^2\frac{\d z}{z^2}} < + \infty.
    \end{equation*}
\end{remark}

Similarly, we can deduce the log-Sobolev inequality for the symmetric Cauchy distribution with scale parameter $\gamma$.
\begin{corollary}[Log-Sobolev inequality for the symmetric Cauchy distribution]
    Let $X \sim \mathrm{Cauchy}(0, \gamma)$. Then, for every measurable function $F\colon\R\to(0,+\infty)$ such that $\esp{F(X)}<+\infty$
    and $\esp{F(X)|\log F(X)|}<+\infty$, we have
    \begin{multline*}
        \esp{F(X)\log F(X)} - \esp{F(X)}\log\esp{F(X)} \\
        \le  \frac{\gamma}{\pi} \int_{\R} \esp{F(X+z) \left(\log F(X+z)-\log F(X)-1\right) + F(X)} \frac{\d z}{z^2} \cdotp
    \end{multline*}
\end{corollary}
For the concentration inequality, one recovers exactly the concentration inequality for $\alpha$-stable distributions stated in Theorem~\ref{th:concentration_stable}
by specializing to the case $\alpha = 1$.

\section{Stable CLT for non-integrable increments}
\label{sec:stable_CLT_non_integrable}

Let $\alpha\in(0,1)$ be fixed throughout this section. 
We consider a non-negative random variable $X$ in the domain of attraction of a positive $\alpha$-stable distribution, that is,
\begin{equation}
    \label{eq:tail-general}
    \P(X\geq x)=x^{-\alpha}L(x),
    \qquad x\geq x_0,
\end{equation}
for some $x_0 > 0$, where $L$ is slowly varying at infinity.

Let $\Phi$ be a Poisson point process on $E = \R_+\setminus\{0\}$ with intensity measure
\begin{equation*}
    \nu(\d x)=\alpha x^{-\alpha-1}\d x.
\end{equation*}
For almost every configuration of $\Phi$, there are finitely many points in $[r,+\infty)$ and infinitely many points in $(0,r)$, for every $r>0$. 
Moreover,
\begin{equation*}
    \int_E(1\wedge x)\,\nu(\d x)<+\infty,
\end{equation*}
so that $\displaystyle \int_E x\,\Phi(\d x)$ is finite almost surely.
The limiting random variable is defined by
\begin{equation*}
    S_\alpha = \int_E x\,\Phi(\d x).
\end{equation*}
By the LePage representation,
\begin{equation*}
    S_\alpha \overset{D}{=} \sum_{i=1}^\infty\Gamma_i^{-1/\alpha},
\end{equation*}
where $(\Gamma_i)_{i\geq1}$ are the arrival times of a rate-one Poisson process. 


We now consider a sequence $(X_k)_{k\geq1}$ of independent copies of $X$.
Let $(a_n)_{n\geq1}$ be a normalizing sequence for which the stable limit theorem of Theorem~\ref{thm:samo:taqqu:domain} holds, and set
\begin{equation*}
    X_{n,i}=\frac{X_i}{a_n}, \quad i=1,\ldots,n.
\end{equation*}
Since $x\mapsto\P(X\geq x)$ is regularly varying with index $-\alpha$, the sequence $(a_n)$ may be chosen regularly varying with index $1/\alpha$.
In particular, it can be written as
\begin{equation*}
    a_n=n^{1/\alpha}L_0(n),
\end{equation*}
for some slowly varying function $L_0$. Then,
\begin{equation*}
    S_n\coloneqq\sum_{j=1}^n X_{n,j}
    =\frac{X_1+\cdots+X_n}{a_n}
    \cvdist S_\alpha
\end{equation*}
where, by the LePage representation,
\begin{equation*}
    S_\alpha\eqdist\sum_{i=1}^\infty\Gamma_i^{-1/\alpha}.
\end{equation*}
Our goal is to quantify this convergence using the Poisson point process underlying the LePage representation.

\subsection{General result}
\label{sec:general_result}
We can do a similar representation for the random walk $S_n$ with a binomial point process $\Phi_n$ defined by
\begin{equation*}
    \Phi_n \coloneq \sum_{i=1}^{n} \delta_{X_{n,i}} = \sum_{i=1}^{n} \delta_{\frac{X_i}{a_n}}.
\end{equation*}
Then, it holds that
\begin{equation*}
    S_n=\int_E x\,\Phi_n(\d x).
\end{equation*}
The intensity measure of $\Phi_n$ is given by:
\begin{equation*}
    \nu_n(A)=n\,\P\left(\frac{X}{a_n}\in A\right),
\end{equation*}
and, in particular, for every $x>0$ such that $a_n x \geq x_0$, we have
\begin{align}
    \nu_n([x,+\infty)) &= n \, \P(X\geq a_n x) \notag\\
    &= x^{-\alpha} n \, \P(X \geq a_n) \frac{L(a_nx)}{L(a_n)} \cdotp \label{eq:tail-nu-n}
\end{align}

In the following, for $0<\varepsilon<\alpha<1$, we consider the function
\begin{equation}
    \label{eq:varphi_beta}
    \varphi_\varepsilon(x)=x^\varepsilon\wedge x, \quad x\geq0.
\end{equation}
We denote by $\F_\varepsilon$ the set of functions $\psi\colon\R_+\to\R$ such that $\psi(0)=0$ and
\begin{equation*}
    |\psi(x)-\psi(y)| \le \varphi_\varepsilon(|x-y|), \quad x,y\geq0.
\end{equation*}

\begin{remark}
    \label{remark:concave_tr_tails}
    The function $\varphi_\varepsilon$ is increasing, concave, vanishes at zero, and satisfies $\varphi_\varepsilon(x)\leq x$ for every $x\geq0$.
    In particular, it is subadditive and
    \begin{equation*}
        d_\varepsilon(x,y)=\varphi_\varepsilon(|x-y|)
    \end{equation*}
    defines a metric on $\R_+$; see~\cite{Chen2022}. Thus, $\F_\varepsilon$ is the class of functions vanishing at zero that are $1$-Lipschitz
    with respect to $d_\varepsilon$. Moreover, every $\psi\in\F_\varepsilon$ is absolutely continuous and satisfies $|\psi'|\leq 1$, almost everywhere.
\end{remark}

We introduce the relative tail discrepancy
\begin{equation}
    \label{eq:def-rho}
    \rho_n(x) \coloneqq \frac{\nu_n([x,+\infty))}{\nu([x,+\infty))} - 1 = x^\alpha n \, \P(X\geq a_nx)-1.
\end{equation}
For $a_n x \geq x_0$, this can also be written as
\begin{equation}
    \label{eq:rho-L-general}
    1+\rho_n(x) = n \, \P(X\geq a_n) \frac{L(a_nx)}{L(a_n)}.
\end{equation}

Finally, for $r>0$, we set
\begin{equation}
    \label{eq:def-J}
    J_n(r) \coloneqq \int_{[r,+\infty)} \varphi_\varepsilon(x)\, |\nu_n-\nu|(\d x), 
\end{equation}
where $|\nu_n-\nu|$ denotes the total variation measure of the signed measure $\nu_n-\nu$ on $[r,+\infty)$.
Our main result of this section is the following theorem.
\begin{theorem}
    \label{thm:general-rev}
    Assume~\eqref{eq:tail-general} with $\alpha\in(0,1)$. 
    Let $(a_n)_{n\geq1}$ be a sequence of positive numbers and let $(r_n)_{n\geq1}$ be a sequence in $(0,1]$ such that
    \begin{equation*}
        r_na_n\geq x_0 \quad \text{and} \qquad r_n a_n \longrightarrow + \infty.
    \end{equation*}
    There exist a constant $C=C(\alpha)>0$ and an integer $n_0$, depending on the law of $X$ and on the sequence $(r_na_n)$, 
    such that, for every $n \geq n_0$ and every $\psi\in\F_\varepsilon$,
    \begin{equation}
        \label{eq:general-rev}
        \left| \esp{\psi(S_n)}-\esp{\psi(S_\alpha)} \right| 
        \le C \left[\bigl(1+\rho_n(r_n) \bigr) \left( r_n^{1-\alpha}+\frac1{nr_n^\alpha} \right) +J_n(r_n) \right].
    \end{equation}
\end{theorem}
This convergence is reminiscent of the classical Poisson approximation of a binomial distribution, which is usually quantified in total variation distance. 
In our setting, we translate the problem of quantifying the distance between the random variables $S_n$ and $S_\alpha$ 
into that of comparing the point processes $\Phi_n$ and $\Phi$. However, the Wasserstein-$1$ distance is not appropriate here, 
since both $S_n$ and $S_\alpha$ have infinite first moments. As in~\cite{Chen2022}, we therefore use the class of test functions $\F_\varepsilon$ introduced above.

For $\psi\in\F_\varepsilon$, we define
\begin{equation*}
    F(\omega) \coloneqq \psi\left(\int_E x \, \omega(\d x)\right),
\end{equation*}
for every configuration $\omega$ for which the integral is finite. Then
\begin{align*}
    \psi(S_n) &= \psi\left(\int_E x\,\Phi_n(\d x)\right) = F(\Phi_n),\\
    \psi(S_\alpha) &= \psi\left(\int_E x\,\Phi(\d x)\right) = F(\Phi).
\end{align*}
Hence, our goal is to control
\begin{equation*}
    \esp{\psi(S_n)} - \esp{\psi(S_\alpha)} = \esp{F(\Phi_n)} - \esp{F(\Phi)}.
\end{equation*}
Fix $r >  0$, for any configuration $\omega$, we denote by $\tronc{\omega}{r}{}$ its restriction to $(0,r)$ 
and by $\tronc{\omega}{}{r}$ its restriction to $[r,+\infty)$. Thus,
\begin{equation*}
    \omega = \tronc{\omega}{r}{} + \tronc{\omega}{}{r}.
\end{equation*}
It follows that
\begin{align*}
    F(\omega) &= F\left(\tronc{\omega}{r}{} + \tronc{\omega}{}{r}\right) \\
    &= \Big( F\left(\tronc{\omega}{r}{} + \tronc{\omega}{}{r}\right) - F\left(\tronc{\omega}{}{r}\right) \Big) + F\left(\tronc{\omega}{}{r}\right).
\end{align*}
Applying this decomposition to $\Phi_n$, we obtain
\begin{align*}
    \esp{F(\Phi_n)} &= \Big( \esp{F\left(\tronc{\Phi_n}{r}{} + \tronc{\Phi_n}{}{r}\right) - F\left(\tronc{\Phi_n}{}{r}\right)}\Big) 
    + \Big( \esp{F\left(\tronc{\Phi_n}{}{r}\right)} \Big) \\
    &= A_1^n + A_2^n.
\end{align*}
The same decomposition holds for $\Phi$, and the corresponding terms are:
\begin{equation*}
    A_1 \coloneqq \esp{F\left(\tronc{\Phi}{r}{} + \tronc{\Phi}{}{r}\right) - F\left(\tronc{\Phi}{}{r}\right)}, \;\; 
    A_2 \coloneqq \esp{F\left(\tronc{\Phi}{}{r}\right)}.
\end{equation*}
Consequently,
\begin{equation}
    \label{eq:single-truncation-decomposition}
    \left| \esp{F(\Phi_n)}-\esp{F(\Phi)} \right| \le |A_1^n|+|A_1|+|A_2^n - A_2|.
\end{equation}
The terms $A_1^n$ and $A_1$ measure the contribution of the atoms below the truncation level $r$, 
whereas $A_2^n-A_2$ compares the restrictions of $\Phi_n$ and $\Phi$ to $B=[r,+\infty)$. Since
\begin{equation*}
    \nu(B)=r^{-\alpha}<+\infty \qquad \text{and} \qquad \nu_n(B)=n \, \P(X\geq a_nr)<+\infty,
\end{equation*}
both restricted processes have finitely many atoms almost surely.
From there, the proof is divided into two parts, but first, we have the following Lemma.
\begin{lemma}
    \label{lem:bound-updated}
    Let $\psi \in \F_{\varepsilon}$ and $\Xi$ be a Poisson or Binomial point process on $\R_+$ with control measure $\mu$. 
    Then, for every Borel sets $A, C \subset \R_+$, we have
    \begin{equation}
        \label{eq:bound-updated}
        \left| \esp{F \left( \Xi |_{C} + \Xi |_{A} \right)} - \esp{F \left( \Xi |_{C} \right)} \right|
        \le \esp{\varphi_\varepsilon \left( \int_A x \d \Xi(x) \right)} \le \int_A \varphi_\varepsilon \d \mu.
    \end{equation}
\end{lemma}
\begin{proof}[Proof of Lemma~\protect\ref{lem:bound-updated}]
    The two configurations $\Xi |_{C} + \Xi |_{A}$ and $\Xi |_{C}$ have total mass differing by $\displaystyle \int_A x \d \Xi(x)$,
    so the first inequality is the definition of $\F_\varepsilon$. For the second, subadditivity of $\varphi_\varepsilon$ gives
    \begin{equation*}
        \varphi_\varepsilon \left( \sum_{x \in \Xi \cap A} x \right) \le \sum_{x \in \Xi \cap A} \varphi_\varepsilon(x),
    \end{equation*}
    and the Campbell-Mecke formula (Theorems~\ref{th:campbell_PPP} and~\ref{th:campbell_BPP}) yields
    \begin{equation*}
        \esp{\sum_{x \in \Xi \cap A} \varphi_\varepsilon(x)} = \int_A \varphi_\varepsilon(x) \d \mu(x),
    \end{equation*}
    and the proof is thus completed.
\end{proof}

\begin{proof}[Proof of Theorem~\ref{thm:general-rev}]
    Fix $n$ and set $r = r_n$. 

    \noindent\textbf{Step 1.} By Lemma~\ref{lem:bound-updated} and $\varphi_\varepsilon(x)\le x$,
    \begin{align*}
        |A_1^n| &\le\int_{[0,r)}x\,\nu_n(\d x) = n \, \esp{\frac{X}{a_n}\indic{\{X<ra_n\}}}\\
        &\le n\int_0^r\P(X\ge a_nx)\,\d x=\frac{n}{a_n}\int_0^{ra_n}\P(X\ge z)\,\d z.
    \end{align*}
    Since $z \mapsto \P(X\ge z)$ is regularly varying with index $-\alpha>-1$ and bounded, 
    Karamata's theorem (see \cite{BinghamGoldieTeugels1987}) gives
    \begin{equation*}
        \int_0^T \P(X\ge z) \, \d z \underset{T \to \infty}{\sim} \frac{T}{1-\alpha} \, \P(X\ge T).
    \end{equation*}    
    Applied with $T=ra_n\to\infty$, it yields for $n\ge n_0$
    \begin{equation*}
        |A_1^n|\le\frac{2}{1-\alpha}\,r\,n\,\P(X\ge ra_n)=\frac{2}{1-\alpha}\,r^{1-\alpha}\big(1+\rho_n(r)\big).
    \end{equation*}
    Moreover,
    \begin{equation*}
        |A_1|\le\int_0^rx\,\nu(\d x)=\frac{\alpha}{1-\alpha}r^{1-\alpha}.
    \end{equation*}

    \noindent\textbf{Step 2.} We set $B=[r,\infty)$ and we write
    \begin{equation*}
        \Phi_{n,B} \coloneq \tronc{\Phi_n}{}{r}, \quad \Phi_B \coloneq \tronc{\Phi}{}{r}.
    \end{equation*}
    We recall that 
    \begin{equation*}
        \left| D_y F(\omega) \right| \le \left| \psi \left( \int x \d \omega(x) + y \right) - \psi \left( \int x \d \omega(x) \right) \right|
        \le \varphi_\varepsilon(y).
    \end{equation*}
    The Stein-Dirichlet representation formula (see~\cite{Decreusefond15}) says that
    \begin{equation*}
        \esp{F(\Phi_{n,B})} - \esp{F(\Phi_B)} = - \, \esp{\int_0^{+ \infty} \LG \PP_t F(\Phi_{n,B}) \d t},
    \end{equation*}
    where $(\PP_t, \; t \ge 0)$ is the Glauber semi-group associated to the Poisson process of intensity $\tronc{\nu}{}{r}$ (the restriction of $\nu$ to $B$) 
    and $\LG$ is defined by
    \begin{equation*}
        \LG F(\omega) = \sum_{x \in \omega} (F(\omega \ominus x) - F(\omega)) + \int_B D_x F(\omega) \d \nu(x).
    \end{equation*}
    In what follows, $\Phi_{n-1,B}^{(n)}$ denotes the leave-one-out process formed by $n-1$ points having the same distribution and the same
    normalization as the points of $\Phi_{n,B}$. In other words, $\Phi_{n-1}^{(n)}$ is given by:
    \begin{equation*}
        \Phi_{n-1}^{(n)} = \sum_{i=1}^{n-1} \delta_{X_{n,i}} = \sum_{i=1}^{n-1} \delta_{\frac{X_i}{a_n}}.
    \end{equation*}
    The Campbell-Mecke formula for binomial processes (see~\ref{th:campbell_BPP}) entails that
    \begin{multline*}
        \esp{\sum_{x \in \Phi_{n,B}} \bigg( \PP_t F(\Phi_{n,B} \ominus x) - \PP_t F(\Phi_{n,B}) \bigg)} \\
        = - \, \esp{\int_B D_x \PP_t F(\Phi_{n-1,B}^{(n)}) \d \nu_n(x)}.
    \end{multline*}
    Adding and subtracting the corresponding integral with respect to $\nu$, we obtain
    \begin{equation}
        \label{eq:step2-decomposition}
        |A_2^n-A_2| \le I_{n,r} + E_{n,r},
    \end{equation}
    where
    \begin{align*}
        I_{n,r} &\coloneqq \int_0^\infty \left|\int_B \esp{D_x\PP_tF\big(\Phi^{(n)}_{n-1,B}\big)} \, (\nu_n-\nu)(\d x)\right| \d t, \\
        E_{n,r} &\coloneqq \int_0^\infty \int_B \left|\esp{D_x\PP_tF(\Phi_{n,B})}-\esp{D_x\PP_tF\big(\Phi^{(n)}_{n-1,B}\big)}\right|\nu(\d x)\,\d t.
    \end{align*}
  
    For the term $I_{n,r}$, the commutation relation $D_x\PP_t=e^{-t}\PP_tD_x$ and the bound $|D_xF| \le \varphi_\varepsilon(x)$ give
    \begin{equation*}
        \left| \esp{D_x\PP_tF(\Phi_{n-1,B}^{(n)})} \right| \le e^{-t}\varphi_\varepsilon(x).
    \end{equation*}
    Therefore,
    \begin{align*}
        I_{n,r} &\le \int_0^\infty e^{-t}\,\d t \int_B\varphi_\varepsilon(x) |\nu_n-\nu|(\d x) \\
        & = J_n(r).
    \end{align*}
    
    It remains to control the leave-one-out term $E_{n,r}$. 
    Using the commutation relation, we obtain
    \begin{multline*}
        \esp{D_x \PP_t F\left(\Phi_{n,B}\right)} - \esp{D_x \PP_t F \left(\Phi_{n-1,B}^{(n)}\right)} \\
        = e^{-t} \, \esp{\PP_t D_x F \left( \Phi_{n-1,B}^{(n)} + \xi_n \right) - \PP_t D_x F \left(\Phi_{n-1,B}^{(n)} \right)} \\
        = \frac{e^{-t}}{n} \int_B \esp{D_y \bigl( \PP_t D_x F \bigr) \left(\Phi_{n-1,B}^{(n)}\right)} \, \nu_n(\d y),
    \end{multline*}
    where
    \begin{equation*}
        \xi_n \coloneq \indic{\left( X_n/a_n \in B \right)} \, \delta_{X_n/a_n}.
    \end{equation*}
    Applying once again the commutation relation yields
    \begin{multline*}
        \esp{D_x \PP_t F \left(\Phi_{n,B}\right)} - \esp{D_x \PP_t F \left(\Phi_{n-1,B}^{(n)}\right)} \\
        = \frac{e^{-2t}}{n} \int_B \esp{\PP_t D_y D_x F \left(\Phi_{n-1,B}^{(n)}\right)} \, \nu_n(\d y).
    \end{multline*}
    Since $|D_xF(\omega)|\le \varphi_\varepsilon(x)$ for every configuration $\omega$, we have 
    \begin{align*}
        |D_yD_xF(\omega)| \le \left| D_x F(\omega \oplus y) \right| + \left| D_x F(\omega) \right|
        \le 2 \varphi_\varepsilon(x).
    \end{align*}
    Therefore,
    \begin{equation*}
        \left| \esp{D_x \PP_t F\left(\Phi_{n,B}\right)} - \esp{D_x \PP_t F\left(\Phi_{n-1,B}^{(n)}\right)} \right|
        \le \frac{2e^{-2t}}{n} \int_B \varphi_\varepsilon(x) \, \nu_n(\d y).
    \end{equation*}
    Consequently, integrating over $t$ and $x$ yields
    \begin{equation*}
        E_{n,r} \le \frac{\nu_n(B)}{n} \int_B \varphi_\varepsilon(x) \, \nu(\d x).
    \end{equation*}
    Since $r\leq1$,
    \begin{align*}
        \int_B\varphi_\varepsilon(x)\,\nu(\d x) &= \alpha\int_r^1x^{-\alpha}\,\d x + \alpha\int_1^\infty x^{\varepsilon-\alpha-1}\,\d x\\
        &\le \frac{\alpha}{1-\alpha} + \frac{\alpha}{\alpha-\varepsilon}.
    \end{align*}
    Moreover,
    \begin{equation*}
        \nu_n(B) = n \, \P(X\geq a_n r) = r^{-\alpha}\bigl(1+\rho_n(r)\bigr).
    \end{equation*}
    Therefore,
    \begin{equation*}
        E_{n,r} \le \left(\frac{\alpha}{1-\alpha} + \frac{\alpha}{\alpha-\varepsilon}\right) \frac{1+\rho_n(r)}{nr^\alpha} \cdotp
    \end{equation*}
    Combining Steps~1 and~2, we obtain
    \begin{equation*}
        \left|\esp{\psi(S_n)}-\esp{\psi(S_\alpha)}\right|
        \le C\left[\big(1+\rho_n(r)\big)\left(r^{1-\alpha}+\frac{1}{nr^\alpha}\right)+J_n(r)\right].
    \end{equation*}
    Taking $r=r_n$ proves~\eqref{eq:general-rev}.
\end{proof}

\subsection{Explicit bounds under a von Mises condition}
In this section, we provide explicit bounds for the right-hand side of~\eqref{eq:general-rev} under a von Mises condition on the density of $X$.
We assume that $X$ has a density $f$ on $[x_0,+\infty)$.
This assumption will allow us to compare the intensity measures of the binomial and Poisson point processes in a weighted total variation distance. 
For $x \geq x_0$, set
\begin{equation}
    \label{eq:von-mises}
    \eta(x) \coloneqq \frac{xf(x)}{\alpha\,\P(X\geq x)}-1.
\end{equation}
Since $L(x)=x^\alpha\P(X\geq x)$, the function $L$ is absolutely continuous on $[x_0,+\infty)$ and, for almost every $x\geq x_0$,
\begin{equation}
    \label{eq:L-eta}
    \frac{xL'(x)}{L(x)} = -\alpha\eta(x).
\end{equation}
In addition to the regular variation assumption~\eqref{eq:tail-general}, we impose the following condition:
\begin{equation}
    \label{eq:von-Mises-condition}
    \lim_{x\to+\infty}\eta(x)=0.
\end{equation}
This condition is stronger than slow variation of $L$. It provides the regularity needed below, and the speed at which $\eta$ converges
to zero will determine the rate in the stable approximation.
Under~\eqref{eq:von-Mises-condition}, and after possibly increasing $x_0$, we may assume that $|\eta(x)|<1$ for almost every $x \ge x_0$.
It follows that, for almost every $x \ge x_0$,
\begin{equation*}
    f(x) = \frac{\alpha(1+\eta(x))}{x} \, \P(X\geq x) > 0.
\end{equation*}
Hence the tail function $x\mapsto\P(X \geq x)$ is continuous and strictly decreasing on $[x_0,+\infty)$. 
Therefore, for all sufficiently large $n$, the equation $n \P(X \ge x) = 1$ has a unique solution on $[x_0,+\infty)$.
We may thus define $a_n$ as the unique solution of this equation, that is,
\begin{equation}
    \label{eq:choice-an-explicit}
    n \, \P(X\geq a_n)=1 \iff a_n^\alpha=nL(a_n).
\end{equation}
Note that we can always write $a_n=n^{1/\alpha} L_0(n)$, since $x \mapsto \P(X\geq x)$ is regularly varying with index $-\alpha$.

Under these assumptions, the restriction of $\nu_n$ to $[x_0/a_n,+\infty)$ is absolutely continuous with respect to $\nu$.
Moreover, for almost every $x \ge x_0/a_n$, we have
\begin{align}
    \frac{\d\nu_n}{\d\nu}(x) &= \frac{n a_nf(a_nx)}{\alpha x^{-\alpha-1}} \notag \\
    &= x^\alpha \, n \, \P(X\geq a_nx) \bigl(1+\eta(a_nx)\bigr) \notag\\
    &= \bigl(1+\rho_n(x)\bigr) \bigl(1+\eta(a_nx)\bigr). \label{eq:density-ratio-rho-eta}
\end{align}
Consequently, we can explicitly write, for $r \geq x_0/a_n$,
\begin{equation}
    \label{eq:def-J-explicit}
    J_n(r) \coloneqq \int_r^{+\infty} \varphi_\varepsilon(x) \left| \frac{\d\nu_n}{\d\nu}(x)-1 \right| \nu(\d x).
\end{equation}
In the following, for all sufficiently large $n$, we set
\begin{equation}
    \label{eq:def-theta}
    \theta_n \coloneqq \operatorname*{ess\,sup}_{z \ge a_n/n} \; |\eta(z)|.
\end{equation}
Since $a_n/n \to \infty$, the condition~\eqref{eq:von-Mises-condition} is equivalent to $\theta_n \to 0$.

Our assumptions may be compared with those of~\cite{Chen2022}. These authors consider two-sided tails on
$\R\setminus[-x_0,x_0]$ and allow for general skewness of the limiting stable distribution.
In the present work, we restrict ourselves to non-negative random variables and hence only need to describe the right tail on $[x_0,+\infty)$.
This corresponds to the one-sided, maximally skewed setting.
On the other hand, our formulation allows for a general slowly varying factor $L$ satisfying the von Mises condition 
and requires only the existence of a density in a neighborhood of infinity, rather than conditions involving higher derivatives of an additive tail remainder.
Thus, the two frameworks are complementary: the setting of~\cite{Chen2022} is more general with respect to signs and skewness,
whereas the present one provides a direct treatment of general slowly varying positive tails under the first-order condition~\eqref{eq:von-Mises-condition}.

The following theorem provides an explicit rate of convergence for the approximation of $S_n$ by $S_\alpha$ under the above assumptions.
\begin{theorem}
    \label{thm:general-rate}
    Assume~\eqref{eq:tail-general} with $\alpha\in(0,1)$, that $X$ has a density on $[x_0,+\infty)$, and that 
    \begin{equation*}
        \eta(x)\underset{x\to+\infty}{\longrightarrow}0.
    \end{equation*}
    Let $(a_n)$ be defined by~\eqref{eq:choice-an-explicit}. 
    There exists a constant $C=C(\alpha)>0$ such that, for all sufficiently large $n$ and every $\psi\in\F_\varepsilon$,
    \begin{equation}
        \label{eq:rate-theta}
        \left| \esp{\psi(S_n)}-\esp{\psi(S_\alpha)} \right| \le C \left( \theta_n + n^{-(1-\alpha)+\alpha\theta_n} \right).
    \end{equation}
    In particular, if there exist $x_1 > 1$, $C_\eta > 0$ and $p>0$ such that
    \begin{equation*}
        |\eta(x)| \le \frac{C_\eta}{(\log x)^p}, \quad\text{for almost every } x \ge x_1,
    \end{equation*}
    then there exists $C'>0$ such that, for all sufficiently large $n$,
    \begin{equation*}
        \left| \esp{\psi(S_n)}-\esp{\psi(S_\alpha)} \right| \le \frac{C'}{(\log n)^p} \cdotp
    \end{equation*}
\end{theorem}

\begin{proof}[Proof of Theorem~\protect\ref{thm:general-rate}]
    We apply Theorem~\ref{thm:general-rev} with $r_n=1/n$. Since
    \begin{equation*}
        a_n=n^{1/\alpha}L_0(n)
    \end{equation*}
    with $1/\alpha>1$, we have
    \begin{equation*}
        \frac{a_n}{n}\longrightarrow+\infty.
    \end{equation*}
    In particular, $r_n a_n \geq x_0$ for all sufficiently large $n$.

    For $x \ge 1/n$, set
    \begin{equation*}
        \Lambda_n(x) \coloneqq \frac{L(a_nx)}{L(a_n)} = 1+\rho_n(x).
    \end{equation*}
    By~\eqref{eq:L-eta},
    \begin{equation*}
        \log\Lambda_n(x) = -\alpha \int_{a_n}^{a_nx} \eta(z)\,\frac{\d z}{z} \cdotp
    \end{equation*}
    Since $x \geq 1/n$, every $z$ lying between $a_n$ and $a_nx$ satisfies $z \geq a_n/n$, and thus $|\eta(z)| \le \theta_n$. 
    Therefore,
    \begin{equation}
        \label{eq:bound-log-Lambda}
        |\log\Lambda_n(x)| \le \alpha\theta_n|\log x|.
    \end{equation}
    It follows that
    \begin{equation*}
        \Lambda_n(x) \leq \bigl(x\vee x^{-1}\bigr)^{\alpha\theta_n}.
    \end{equation*}
    Moreover,
    \begin{equation*}
        \frac{\d\nu_n}{\d\nu}(x) = \Lambda_n(x)\bigl(1+\eta(a_nx)\bigr).
    \end{equation*}
    Using $|e^w-1|\leq |w|e^{|w|}$ and~\eqref{eq:bound-log-Lambda}, we get
    \begin{align*}
        \left| \frac{\d\nu_n}{\d\nu}(x)-1 \right| &\le |\eta(a_nx)|\Lambda_n(x) + |\Lambda_n(x)-1| \\
        &\le \theta_n \bigl(1+\alpha|\log x|\bigr) \bigl(x\vee x^{-1}\bigr)^{\alpha\theta_n}.
    \end{align*}
    Hence,
    \begin{multline*}
        J_n(1/n) \le \theta_n \int_{1/n}^{+\infty} \varphi_\varepsilon(x) \bigl(1+\alpha|\log x|\bigr) \bigl(x\vee x^{-1}\bigr)^{\alpha\theta_n} \nu(\d x) \\
        \shoveleft{\le \alpha \theta_n \left( \int_{0}^{1} {x^{-\alpha - \alpha \theta_n}} \left(1+\alpha|\log x|\right) \d x \right.} \\
        + \left. \int_{1}^{+\infty} {x^{\varepsilon-\alpha-1+\alpha\theta_n}} \left(1+\alpha \log x\right) \d x \right).
    \end{multline*}

    We define
    \begin{equation*}
        c_n \coloneqq 1 - \alpha - \alpha \theta_n, \qquad d_n \coloneqq \alpha - \varepsilon - \alpha \theta_n.
    \end{equation*}
    Since $\theta_n \to 0$, we have, for all sufficiently large $n$,
    \begin{equation*}
        \alpha\theta_n \le \frac12 \min\{1-\alpha,\alpha-\varepsilon\} \iff \left( c_n \ge \frac{1-\alpha}{2}, \quad d_n \ge \frac{\alpha-\varepsilon}{2} \right).
    \end{equation*}
    Therefore, for all sufficiently large $n$,
    \begin{align*}
        J_n(1/n) &\le \alpha \theta_n \left( \int_{0}^{1} x^{c_n - 1} \left(1+\alpha|\log x|\right) \d x + \int_{1}^{+\infty} x^{-1 - d_n} \left(1+\alpha \log x\right) \d x \right) \\
        &\le \alpha \theta_n \left( \frac{1}{c_n} + \frac{\alpha}{c_n^2} + \frac{1}{d_n} + \frac{\alpha}{d_n^2} \right) \\
        &\le \alpha \theta_n \left( \frac{2}{1-\alpha} + \frac{4\alpha}{(1-\alpha)^2} + \frac{2}{\alpha-\varepsilon} + \frac{4\alpha}{(\alpha-\varepsilon)^2} \right) \\
        &\lesssim \theta_n.
    \end{align*}
    For the term $1+\rho_n(r_n)$, we take $x=1/n$ in~\eqref{eq:bound-log-Lambda} and we obtain
    \begin{equation*}
        n^{-\alpha\theta_n} \leq \Lambda_n(1/n) \le n^{\alpha\theta_n}.
    \end{equation*}
    Since $\rho_n(1/n)=\Lambda_n(1/n)-1$ and $\Lambda_n(1/n)>0$,
    \begin{equation*}
        1+\rho_n(1/n) = \Lambda_n(1/n) \le n^{\alpha\theta_n}.
    \end{equation*}
    Furthermore,
    \begin{equation*}
        r_n^{1-\alpha} = \frac1{nr_n^\alpha} = n^{-(1-\alpha)}.
    \end{equation*}
    Therefore,
    \begin{equation*}
        \bigl(1+\rho_n(r_n)\bigr) \left(r_n^{1-\alpha} + \frac1{nr_n^\alpha} \right) \le 2n^{-(1-\alpha)+\alpha\theta_n}.
    \end{equation*}
    Combining this estimate with the bound on $J_n(1/n)$ proves~\eqref{eq:rate-theta}.

    Finally, suppose that
    \begin{equation*}
        |\eta(x)| \le C_\eta(\log x)^{-p}.
    \end{equation*}
    Since $a_n/n$ is regularly varying with positive index $1/\alpha-1$, there exists
    \begin{equation*}
        \varsigma=\frac12\left(\frac1\alpha-1\right)>0
    \end{equation*}
    such that, for all sufficiently large $n$,
    \begin{equation*}
        \frac{a_n}{n}\geq n^\varsigma.
    \end{equation*}
    Consequently,
    \begin{equation*}
        \theta_n \le C_\eta \varsigma^{-p}(\log n)^{-p}.
    \end{equation*}
    Moreover, since $\theta_n \to 0$, we have, for all sufficiently large $n$,
    \begin{equation*}
        \alpha \theta_n \le \frac{1-\alpha}{2},
    \end{equation*}
    and hence
    \begin{equation*}
        n^{-(1-\alpha)+\alpha\theta_n} \le n^{-(1-\alpha)/2} = o \left((\log n)^{-p}\right).
    \end{equation*}
    The conclusion follows.
\end{proof}

\begin{remark}[Pareto tails]
    If $\P(X\ge x)=c\,x^{-\alpha}$ for $x\ge x_0$, then $\eta \equiv 0$ on~$[x_0,\infty)$. 
    Moreover, with the normalization~\eqref{eq:choice-an-explicit}, we have, for every $x \geq x_0/a_n$,
    \begin{equation*}
        \nu_n([x,+\infty)) = n c(a_nx)^{-\alpha} = x^{-\alpha} = \nu([x,+\infty)).
    \end{equation*}
    Therefore, $\nu_n = \nu$ on $[x_0/a_n,+\infty)$ and $J_n(1/n)=0$ for all sufficiently large~$n$.
    Theorem~\ref{thm:general-rate} then gives
    \begin{equation*}
        \left| \esp{\psi(S_n)}-\esp{\psi(S_\alpha)} \right| \lesssim n^{-(1-\alpha)}.
    \end{equation*}
    For comparison, \cite{Chen2022} obtains the sharper rate $n^{-1}$ in the $\d_{W_\varepsilon}$-distance for Pareto tails. 
    Our rate $n^{-(1-\alpha)}$ is therefore not optimal in this particular case.
    This loss comes from the general small-jump truncation and binomial leave-one-out estimates used in our Poisson-process approach.
\end{remark}

\begin{remark}[Logarithmically corrected Pareto tails]
    Consider the particular case
    \begin{equation*}
        \P(X\geq x) = (1+\alpha\log x)x^{-\alpha}, \quad x\geq1.
    \end{equation*}
    Then
    \begin{equation*}
        L(x)=1+\alpha\log x
    \end{equation*}
    and
    \begin{equation*}
        \eta(z) = - \frac1{1+\alpha\log z} \cdotp
    \end{equation*}
    In particular, for all sufficiently large $z$,
    \begin{equation*}
        |\eta(z)| \le \frac{1}{\alpha\log z} \cdotp
    \end{equation*}
    Theorem~\ref{thm:general-rate} therefore applies with $p=1$ and gives
    \begin{equation*}
        \left| \esp{\psi(S_n)}-\esp{\psi(S_\alpha)} \right| \lesssim \frac1{\log n} \cdotp
    \end{equation*}
    This logarithmic rate agrees with the one obtained in~\cite{Chen2022} for a distribution whose density is proportional to
    \begin{equation*}
        x\longmapsto \frac{\log x}{x^{1+\alpha}}
    \end{equation*}
    on the positive half-line. Indeed, differentiating the tail considered
    above gives
    \begin{equation*}
        f(x)=\alpha^2(\log x)x^{-\alpha-1}, \quad x>1.
    \end{equation*}
    Thus, the two examples have the same logarithmically corrected Pareto structure and both lead to a rate of order $(\log n)^{-1}$. 
    The present theorem places this example in the more general class determined by the decay of the von Mises function $\eta$.
\end{remark}

\printbibliography[heading=bibintoc]

\end{document}